\documentclass[11pt]{amsart}
\usepackage[margin=1.05in]{geometry}
\usepackage{amssymb,booktabs,longtable,graphicx,hyperref}

\newtheorem{theorem}{Theorem}[section]
\newtheorem{proposition}[theorem]{Proposition}
\newtheorem{lemma}[theorem]{Lemma}
\newtheorem{corollary}[theorem]{Corollary}
\newtheorem*{thmA}{Theorem A}
\newtheorem*{thmB}{Theorem B}
\newtheorem*{thmC}{Theorem C}
\newtheorem*{thmD}{Theorem D}
\newtheorem*{thmE}{Theorem E}
\newtheorem{conjecture}[theorem]{Conjecture}
\theoremstyle{definition}

\newtheorem{question}[theorem]{Question}
\theoremstyle{remark}
\newtheorem{remark}[theorem]{Remark}
\newcommand{\PSL}{\mathrm{PSL}}
\newcommand{\SL}{\mathrm{SL}}
\newcommand{\GL}{\mathrm{GL}}
\newcommand{\Z}{\mathbb{Z}}
\newcommand{\Q}{\mathbb{Q}}
\newcommand{\F}{\mathbb{F}}
\newcommand{\St}{\mathrm{St}}

\newcommand{\rk}{\operatorname{rank}}

\title[Mennicke's groups $G_p$]{Mennicke's groups $G_p$ (Kourovka Problem 8.44),\\ the Picard group, and congruence kernels of prime level}
\author{Mark Vladimir Prizmic}
\address{Independent researcher, Anaheim, California, USA}
\email{markvprizmic@alumni.ucla.edu}
\date{November 2026}
\subjclass[2020]{Primary 20F05; Secondary 20H05, 11F75, 20-08, 57K32}
\keywords{Kourovka Notebook, Mennicke groups, triangle groups, congruence kernel, Picard group, Bianchi groups, Fox calculus, non-congruence subgroups}

\newcommand{\PMAX}{653}
\newcommand{\NTOT}{56}
\newcommand{\NINF}{22}
\newcommand{\NFIN}{34}

\newcommand{\CUSPONLY}{197, 349, 557}
\newcommand{\MAXMULT}{6}
\newcommand{\ORDERS}{$3,4,5,6,10,12$}

\newcommand{\BMAX}{853}

\newcommand{\NBPOS}{21}
\newcommand{\NBZERO}{50}

\newcommand{\NALIST}{23}

\newcommand{\NCALL}{41, 53, 61, 73, 89, 101, 109, 181}
\newcommand{\NCMAXIDX}{1110}
\newcommand{\NCLIST}{61, 73, 109, 181}

\newcommand{\NCMAX}{181}
\newcommand{\NCREST}{$37$, $149$, $173$}

\newcommand{\ALISTB}{29,\allowbreak 97,\allowbreak 113,\allowbreak 137,\allowbreak 157,\allowbreak 193,\allowbreak 229,\allowbreak 233,\allowbreak 241,\allowbreak 257,\allowbreak 277,\allowbreak 337,\allowbreak 401,\allowbreak 433,\allowbreak 509,\allowbreak 541,\allowbreak 569,\allowbreak 577,\allowbreak 593,\allowbreak 709,\allowbreak 733,\allowbreak 757,\allowbreak 853}
\newcommand{\FINLISTB}{5,\allowbreak 13,\allowbreak 17,\allowbreak 37,\allowbreak 41,\allowbreak 53,\allowbreak 61,\allowbreak 73,\allowbreak 89,\allowbreak 101,\allowbreak 109,\allowbreak 149,\allowbreak 173,\allowbreak 181,\allowbreak 269,\allowbreak 281,\allowbreak 293,\allowbreak 313,\allowbreak 317,\allowbreak 353,\allowbreak 373,\allowbreak 389,\allowbreak 397,\allowbreak 409,\allowbreak 421,\allowbreak 449,\allowbreak 457,\allowbreak 461,\allowbreak 521,\allowbreak 601,\allowbreak 613,\allowbreak 617,\allowbreak 641,\allowbreak 653}

\newcommand{\OPENSMALL}{$p\in\{37,149,173\}$}
\newcommand{\NCQLIST}{41, 53, 61, 73, 89, 101, 109, 181}
\begin{document}

\begin{abstract}
For primes $p\equiv1\pmod 4$, Mennicke asked (Kourovka Notebook, Problem~8.44) whether the groups $G_p=\langle a,b\mid a^2=b^p=(ab)^3=(b^rab^{-2r}a)^2=1\rangle$, with $r^2\equiv-1\pmod p$, are infinite for all but finitely many $p$. Let $N_p$ be the kernel of $G_p\to\PSL(2,p)$. Using Fox calculus with explicit models of the irreducible representations of $\PSL(2,p)$ over finite fields, we determine $N_p^{ab}\otimes\Q$ for all $p\le\PMAX$; it is nonzero for \NINF{} of these \NTOT{} primes. Exact computations prove that $G_p$ is infinite for \NALIST{} primes up to \BMAX{} and, using non-congruence subgroups, for eight further primes where $N_p^{ab}$ is finite. For $p\le181$ the problem is settled except for $p\in\{37,149,173\}$. We also show that $G_p$ maps onto $\PSL_2(\Z[i])/E(\mathfrak p)$, linking the problem to congruence kernels of the Picard group. Our data agree with the 1982 tables of Elstrodt, Grunewald and Mennicke.
\end{abstract}

\maketitle

\section{Introduction}

Problem 8.44 of the Kourovka Notebook~\cite{K} (J.~Mennicke, 8th issue, 1982) reads:
\emph{Prove or disprove that for all, but finitely many, primes $p$ the group}
$G_p=\langle a,b\mid a^2=b^p=(ab)^3=(b^rab^{-2r}a)^2=1\rangle$, \emph{where $r^2+1\equiv0\pmod p$, is infinite.}
The problem notes that $G_p$ is finite for $p\le 17$ and that \emph{a solution of this problem would have interesting topological applications}.
These groups belong to the family of Problem~7.39 (see \S\ref{sec:739}), and are related to the arithmetic of $\PSL_2(\Z[i])$~\cite{GM,EGM}.
As of the 21st edition (2026, arXiv:1401.0300v48), no further cases are recorded.

The relations of $G_p$ hold in $\PSL(2,p)$ (Lemma~\ref{lem:epi}), so there is an exact sequence $1\to N_p\to G_p\xrightarrow{\varphi}\PSL(2,p)\to1$.
In particular $G_p$ is infinite as soon as $N_p^{ab}$ is infinite.
Our main results are as follows.

\begin{thmA}[exact]
$G_p$ is infinite for the following \NALIST{} primes:
\begin{center}\begin{minipage}{0.9\textwidth}\centering $p\in\{\ALISTB\}$.\end{minipage}\end{center}
For each such $p$ there is an explicit subgroup $K\le\PSL(2,p)$ whose preimage $\varphi^{-1}(K)$ has infinite abelianization. For $p=29$, $K=D_{30}$; otherwise $K=C_p\rtimes C_k$ lies in a Borel subgroup and has index at most $10(p+1)$. See Tables~\ref{tab:wit} and~\ref{tab:exact}.
\end{thmA}

\begin{thmC}[exact]
For every prime $p\equiv1\pmod4$ with $p\le\BMAX$, Table~\ref{tab:exact} gives the exact multiplicities in $N_p^{ab}\otimes\Q$ of the Steinberg character, of the half-degree characters $\eta^\pm$, and of the rational principal series characters $\pi^{(3)},\pi^{(4)},\pi^{(6)}$. The table lists the \NBPOS{} primes for which at least one of them is nonzero; for the other \NBZERO{} primes in the range, all of them vanish.
\end{thmC}

\begin{thmB}[computational]
Let $p\equiv1\pmod4$ be prime with $p\le\PMAX$.
\begin{enumerate}
\item For the \NFIN{} primes listed in~\eqref{eq:fin}, $N_p^{ab}$ is finite. In fact $N_p^{ab}$ has no $\ell$-torsion for any of the auxiliary primes $\ell$ used.
\item For the remaining \NINF{} primes, every irreducible constituent of $N_p^{ab}\otimes\Q$ appears in Table~\ref{tab:main}. The multiplicities shown are upper bounds, and they equal the true multiplicities unless both auxiliary primes divide the torsion of $N_p^{ab}$. Every constituent is nonzero for both choices of auxiliary primes. Theorems~A and~C show positivity in characteristic zero for all of these primes except \CUSPONLY.
\end{enumerate}
\end{thmB}

\begin{thmD}[\S\ref{sec:picard}]
Let $\mathfrak p=(p,i-r)\subset\Z[i]$, so that $\Z[i]/\mathfrak p=\F_p$ with $i\mapsto r$. Then $a\mapsto\pm\begin{pmatrix}0&-1\\1&0\end{pmatrix}$, $b\mapsto\pm\begin{pmatrix}1&1\\0&1\end{pmatrix}$ defines an epimorphism
\[
\psi\colon G_p\twoheadrightarrow \PSL_2(\Z[i])/E(\mathfrak p)
\]
compatible with the maps to $\PSL(2,p)$. Hence $N_p$ maps onto the congruence kernel $\Gamma(\mathfrak p)/E(\mathfrak p)$, and
\[
\rk N_p^{ab}\ \ge\ \dim H^1_!\big(\Gamma(\mathfrak p)\backslash\mathbb H^3;\Q\big).
\]
In particular, for every prime in~\eqref{eq:fin}, $\Gamma(\mathfrak p)$ has no interior (cuspidal) cohomology.
\end{thmD}

\begin{thmE}[exact; \S\ref{sec:noncong}]
$G_p$ is also infinite for $p\in\{\NCLIST\}$, although $N_p^{ab}$ is finite for these primes. The same holds for $p=41$, $53$, $89$ and $101$. In each case the witness is a finite-index subgroup of the preimage of a subgroup of a Borel subgroup: for $p\in\{\NCLIST\}$ a cyclic cover of index at most \NCMAXIDX{} in $G_p$ (Table~\ref{tab:noncong}), and for $p=41,53,89,101$ the kernel of an epimorphism of the Borel preimage onto $\PSL(2,7)$, $\PSL(2,7)$, $A_6$, $A_5$ respectively. Moreover, $G_{37}\not\cong\PSL(2,37)$, and $N_p$ is nonsolvable for $p\in\{37,41,53,89,101,173\}$ (Proposition~\ref{prop:nontriv}).
\end{thmE}

Combining Theorems~A and~E: among the primes $p\equiv1\pmod4$ with $p\le181$, $G_p$ is finite for $p\le17$, and infinite for every other $p$ except possibly \OPENSMALL. 

The primes in the range for which $N_p^{ab}$ is finite are
\begin{equation}\label{eq:fin}
\begin{minipage}{0.85\textwidth}\centering $p\in\{\FINLISTB\}$.\end{minipage}
\end{equation}
For $p\le17$, $G_p\cong\PSL(2,p)$. For $p\in\{\NCALL\}$, $G_p$ is nevertheless infinite (Theorem~E). For the other primes in~\eqref{eq:fin} the question remains open; see \S\ref{sec:open}. The smallest open case is $p=37$, where $N_{37}\ne1$ but no finite-index subgroup with infinite abelianization has been found (Question~\ref{q:37}).

\medskip
\noindent\textbf{Observations.}
\begin{enumerate}
\item The infinite cases become more frequent beyond $p\approx 100$, but in our range they do not approach density one (Figure~\ref{fig:frac}). The fraction of primes $q\le p$ with $N_q^{ab}$ infinite rises to about $0.4$ near $p\approx250$ and then stays roughly constant. Taken alone, abelian invariants of $N_p$ therefore cannot settle Problem~8.44 numerically; for many $p$, infiniteness, if true, must come from non-abelian information. Theorem~E shows that such information is available: of the primes $p\le\NCMAX$ with $N_p^{ab}$ finite, $G_p$ is nevertheless infinite for $p\in\{\NCALL\}$.
\item Every multiplicity observed is at most \MAXMULT.
\item Apart from $\St$ and $\eta^\pm$, each constituent that occurs is attached to a character $\theta$ (principal series) or $\nu$ (cuspidal) of small order, namely one of \ORDERS. For orders $3,4,6$ the character is rational-valued. Galois-conjugate characters always occur together with equal multiplicity, as Lemma~\ref{lem:semi} requires; the computation does not impose this, so it serves as an internal check.
\end{enumerate}

\section{Preliminaries}

\subsection{The epimorphism}
Write $u(x)=\begin{pmatrix}1&x\\0&1\end{pmatrix}$ and $w_0=\begin{pmatrix}0&-1\\1&0\end{pmatrix}$ in $\SL(2,p)$, and $S=\PSL(2,p)$.

\begin{lemma}\label{lem:epi}
For $x,y\in\F_p$ we have $\operatorname{tr}\big(u(x)w_0u(y)w_0\big)=xy-2$. Consequently $a\mapsto \pm w_0$, $b\mapsto\pm u(1)$ defines an epimorphism $\varphi\colon G_p\to S$ whenever $xy=2$ in the last relator; in $G_p$, $(x,y)=(r,-2r)$.
\end{lemma}
\begin{proof}
A direct computation gives $w_0u(y)w_0=\begin{pmatrix}-1&0\\y&-1\end{pmatrix}$, so the trace is $xy-2$. An element of trace $0$ in $\SL(2,p)$ has order $4$, hence order $2$ in $S$. The element $w_0u(1)$ has trace $1$, hence order $3$ in $S$. The images generate $S$.
\end{proof}

For every $p\equiv 1\pmod 4$ with $p\le 97$, \textsf{GAP} shows that this epimorphism is unique up to automorphisms of $S$. We always use $N_p=\ker\varphi$ with $\varphi$ as in Lemma~\ref{lem:epi}.

\begin{lemma}\label{lem:sign}
$G_p$ does not depend on the choice of the root $r$, up to isomorphism.
\end{lemma}
\begin{proof}
In $\Delta=\langle a,b\mid a^2,b^p,(ab)^3\rangle$ we have $(ab^{-1})^{-1}=ba^{-1}=ba$, and $(ba)^3=a^{-1}(ab)^3a=1$. Hence $(ab^{-1})^3=1$, so $\alpha\colon a\mapsto a$, $b\mapsto b^{-1}$ is an automorphism of $\Delta$. It maps $(b^rab^{-2r}a)^2$ to $(b^{-r}ab^{2r}a)^2$, the relator for $-r$.
\end{proof}

\subsection{Transfer and multiplicities}
Let $k$ be a field in which $|S|$ is invertible. For a $k[S]$-module $V$, inflated to $G_p$, the five-term exact sequence~\cite{Brown} and $H^i(S;V)=0$ for $i>0$ give
\begin{equation}\label{eq:infres}
H^1(G_p;V)\;\cong\;H^1(N_p;V)^S\;=\;\operatorname{Hom}_S(N_p^{ab}\otimes k,\,V).
\end{equation}
All irreducible characters of $S$ are real when $p\equiv1\pmod4$. Hence for an absolutely irreducible $V_\chi$ (over $k=\Q$ or $\overline\F_\ell$, $\ell\nmid|S|$), $\dim H^1(G_p;V_\chi)$ equals the multiplicity $m_\chi(k)$ of $V_\chi$ in $N_p^{ab}\otimes k$.

\begin{lemma}\label{lem:semi}
For $\ell\nmid|S|$, $m_\chi(\overline\F_\ell)\ge m_\chi(\overline\Q)$, with equality unless $\ell$ divides the order of the torsion subgroup of $N_p^{ab}$.
Moreover $m_\chi(\overline\Q)$ is constant on Galois orbits of characters.
\end{lemma}
\begin{proof}
The torsion-free quotient $L=N_p^{ab}/\mathrm{tors}$ is a $\Z[S]$-lattice. Its reduction $L/\ell L$ is a quotient of $N_p^{ab}/\ell$ and has the same Brauer character as $L\otimes\Q$. Since $\ell\nmid|S|$, all these modules are semisimple, which gives the inequality. Equality holds when $\mathrm{tors}/\ell=0$. Galois invariance holds because $N_p^{ab}\otimes\Q$ is defined over $\Q$.
\end{proof}

\begin{lemma}[transfer]\label{lem:transfer}
For $K\le S$, $\rk\,\varphi^{-1}(K)^{ab}=\sum_\chi m_\chi(\overline\Q)\,\langle\chi,1_K^S\rangle$.
\end{lemma}
\begin{proof}
$H_1(\varphi^{-1}(K);\Q)\cong H_1(N_p;\Q)_K\cong H_1(N_p;\Q)^K$, then apply Frobenius reciprocity.
\end{proof}

\subsection{Fox calculus}
Let $\rho\colon G_p\to \GL(V)$ with $V^{G_p}=0$, and write $R_1,\dots,R_4$ for the relators. Then $Z^1=\{(v_a,v_b): \sum_{x}\rho(\partial R_i/\partial x)v_x=0\ \forall i\}$ and $\dim B^1=\dim V$. So
\begin{equation}\label{eq:fox}
\dim H^1(G_p;V)=\dim V-\rk\,\mathcal{F}_\rho,\qquad \mathcal{F}_\rho=\big(\rho(\partial R_i/\partial x)\big)_{i,\,x}\in M_{4d\times 2d}.
\end{equation}
Here $\partial/\partial x$ is the Fox derivative~\cite{Fox}. For $V=1\oplus\St$ we add $1$ to the right-hand side, using $G_p^{ab}=1$.

\section{Method}\label{sec:method}

\subsection{Models of the irreducible representations}
We work over a prime field $\F_\ell$ with $\ell<2^{31}$ and $\ell\nmid|S|$, chosen so that $\F_\ell$ contains the values of the characters below. For principal series we take $\ell\equiv1\pmod{p(p-1)}$; for cuspidal representations, $\ell\equiv1\pmod{p(p+1)}$, which suffices because $\nu$ is trivial on $\F_p^\times$. For $p\le449$ we used instead a single $\ell\equiv1\pmod{p(p^2-1)}$; for $p\in\{29,97,137\}$ both choices were run and agree. Let $\psi(x)=\zeta_p^x$.
\begin{itemize}
\item \emph{Principal series.} For an even character $\theta$ of $\F_p^\times$, let $\pi_\theta$ act on functions on $\mathbb{P}^1(\F_p)$ by $(\pi_\theta(g)f)(z)=\theta(t)f(z')$, where $v_zg=t\,v_{z'}$ for the standard representatives $v_z$. These representations are irreducible of degree $p+1$ for $\theta^2\ne1$. For $\theta=1$ we get $1\oplus\St$. For $\theta$ quadratic we get the sum of the two characters of degree $(p+1)/2$, which have equal multiplicity by Lemma~\ref{lem:semi}.
\item \emph{Cuspidal series.} For a character $\nu$ of $\F_{p^2}^\times$ that is trivial on $\F_p^\times$, with $\nu^{p-1}\ne\nu^{1-p}$, we use the Kirillov model on functions on $\F_p^\times$~\cite{PS,Bump}:
\[
\pi\!\begin{pmatrix}a&b\\0&d\end{pmatrix}\!f(y)=\psi(by/d)\,f(ay/d),\qquad
\pi\!\begin{pmatrix}0&1\\-1&0\end{pmatrix}\!f(y)=\sum_{x\in\F_p^\times} j(xy)f(x),
\]
with $j(u)=-\tfrac1p\sum_{t\in\F_{p^2},\,N(t)=u}\psi(t+\bar t)\,\nu(t)$. Elements outside the Borel subgroup are evaluated through the Bruhat decomposition.
\end{itemize}
Each model is checked numerically. We verify $\pi(g)\pi(h)=\pi(gh)$ for random $g,h\in\SL(2,p)$ and $\pi(-1)=1$. We also check the traces on $u(1)$, on a split torus generator and on a nonsplit torus generator against the character table. This guards against errors in the formulas, including the normalisation of $j$.

\subsection{Algorithm}
For each $p$ we take one character from each Galois orbit, together with $1\oplus\St$ and the quadratic principal series. For each, we compute $\dim H^1(G_p;V_\chi\otimes\F_\ell)$ via~\eqref{eq:fox}. When the value is positive, we compute every member of the orbit. Everything is done for two primes $\ell$.
By Lemma~\ref{lem:semi}, a zero for a representative proves that the whole orbit has multiplicity zero over $\Q$. The positive values were identical for the two primes in every case.
The matrices have size at most $4(p+1)\times2(p+1)$, and the number of orbits is $O(\tau(p-1)+\tau(p+1))$. For $p\approx 500$ the computation takes a few minutes in Python/NumPy.

\subsection{Exact witnesses}\label{ssec:wit}
For $K=C_p\rtimes C_k$ inside a Borel subgroup ($k\mid\tfrac{p-1}{2}$), direct character computation gives
$\langle\St,1_K^S\rangle=1$; $\langle\pi_\theta,1_K^S\rangle=2$ if $\theta|_{C_k}=1$ and $0$ otherwise; each half-degree constituent contributes $1$ if the quadratic character is trivial on $C_k$; and cuspidal characters contribute $0$.
Lemma~\ref{lem:transfer} therefore predicts $\rk\,\varphi^{-1}(K)^{ab}$ from the multiplicities. We computed this rank exactly in \textsf{GAP}~4.14 with \texttt{AbelianInvariants}, which uses Reidemeister--Schreier and integral Smith normal form, for the smallest-index $K$ of this form with positive prediction.
In every case the exact rank equals the prediction (Table~\ref{tab:wit}). Since a positive exact rank shows that $G_p$ is infinite, this proves Theorem~A. It also confirms the multiplicities that the witness detects.
When only cuspidal constituents occur, no subgroup of the Borel subgroup detects them. The smallest suitable $K$ is then $D_{p+1}$, the stabiliser of a pair $\{z,z^p\}$ with $z\in\F_{p^2}\setminus\F_p$, of index $p(p-1)/2$. Every cuspidal character has exactly one fixed vector under it. With the same direct permutation approach this gives the exact result for $p=29$ (index $406$: $\Z\oplus\Z/2$) and reproduces $\rk=0$ for $p=61$ (index $1830$) in seconds. For $p=197$ (index $19306$), however, the computation did not finish within about two CPU-hours, so the cuspidal-only cases $p\in\{\CUSPONLY\}$ rest on the modular computation alone.

\subsection{The exact Borel-type scan}
For $e\mid\frac{p-1}2$, let $\Lambda_e\le\F_p^\times$ be the subgroup of index $e$. Since $-1\in\Lambda_e$, $S$ acts on $X_e=(\F_p^2\setminus0)/\Lambda_e$, a set of size $e(p+1)$. The point stabilisers are the groups $K_e=C_p\rtimes C_{(p-1)/2e}$.
We give \textsf{GAP} the permutations induced by $\varphi(a),\varphi(b)$ on $X_e$ directly, which avoids searching for the epimorphism, and compute $\rk\,\varphi^{-1}(K_e)^{ab}$ exactly. By \S\ref{ssec:wit},
\[
r_1=m_{\St},\quad r_2=m_{\St}+m_{\eta^+}+m_{\eta^-},\quad r_3=m_{\St}+2m_{\pi^{(3)}},
\]
\[
r_4=r_2+2m_{\pi^{(4)}},\quad r_6=r_2+2m_{\pi^{(3)}}+2m_{\pi^{(6)}},
\]
where $r_e$ denotes the rank for $K_e$. These equations determine the multiplicities in Theorem~C. In the common range, they agree with the Fox-calculus values in every case.

\section{Validation}\label{sec:739}

\subsection{Comparison with direct computation}
For $p\in\{5,13,17,29,37,41,53,61,73,89\}$ we computed $\rk\,\varphi^{-1}(K)^{ab}$ exactly in \textsf{GAP}. We used every conjugacy class of subgroups $1<K<S$ of index at most $2000$, together with a set of subgroups whose permutation characters together contain every nontrivial irreducible character.
Solving the resulting system of Lemma~\ref{lem:transfer} for non-negative integers $m_\chi$ gives a unique solution. It agrees with the Fox-calculus result: zero, except for $p=29$, where $N_{29}^{ab}\otimes\Q$ is the cuspidal representation of degree $28$ with $\nu$ of order $3$, with multiplicity $1$.
For $p=5,13,17$ coset enumeration gives $G_p\cong\PSL(2,p)$, in agreement with the Notebook.

\subsection{Problem 7.39}
Problem~7.39 concerns $G(p,\sigma)=\langle a,b\mid a^p,(ab)^3,b^2,(a^\sigma ba^{2/\sigma}b)^2\rangle$. Exchanging the names of the generators, $G_p=G(p,r)$ with $2/r\equiv-2r$. The same algorithm applies to $G(p,\sigma)$ with $(x,y)=(\sigma,2/\sigma)$ in Lemma~\ref{lem:epi}.

\begin{enumerate}
\item \emph{Degenerate case.} For $\sigma\in\{\pm1,\pm2\}$ we obtain $\rk N^{ab}=4902$ for $p=41$ and $5700$ for $p=43$. These equal $2g$, where $2g-2=|S|(\tfrac16-\tfrac1p)$ is the genus count for the torsion-free kernel of $\Delta(2,3,p)\to S$. That is the maximum possible value, since $N$ is a quotient of this surface group. This gives an independent check of the whole pipeline.
\item For $p=43$ and every $\sigma\notin\{\pm1,\pm2\}$, $N^{ab}$ is finite. This agrees with the statement in~7.39, provided the degenerate values $\sigma\equiv\pm1,\pm2$ are excluded. For $\sigma=4$, which the Notebook gives as an example with $N=1$, we find $N^{ab}=0$ for $p=41,43$, as expected.
\item For $p=41$, with the presentation exactly as printed, $N^{ab}$ is infinite for $\sigma^2\equiv-2$: the Steinberg character occurs once, and \textsf{GAP} confirms that the Borel preimage has abelianization $\Z\oplus\Z/2\oplus\Z/4\oplus\Z/5$. $N^{ab}$ is finite for $\sigma^2\equiv2$.
The Notebook gives the infinite example as $\sigma^2\equiv2\pmod{41}$. We believe this reflects a sign convention in the original computation, for instance a different matrix model for the generators.
\end{enumerate}

\subsection{Nontriviality of $N_p$}
\begin{proposition}\label{prop:nontriv}
For every prime $p\equiv1\pmod4$ with $29\le p\le 101$, we have $N_p\ne1$, so $G_p\not\cong\PSL(2,p)$. Moreover, $N_p$ is not solvable for $p\in\{37,41,53,89,101,173\}$: $N_{37}$, $N_{89}$, $N_{101}$ and $N_{173}$ map onto $A_5$, and $N_{41}$ and $N_{53}$ map onto $\PSL(2,7)$.
\end{proposition}
\begin{proof}
For $p=29,97$, $N_p$ is infinite (Theorem~A). For nonsolvability, let $K\le S$ be a Borel subgroup and $H=\varphi^{-1}(K)$, of index $p+1$. For $p=37,41,53$, \textsf{GAP} (\texttt{GQuotients} applied to a Tietze presentation of $H$ with $3$, $4$, $5$ generators) finds an epimorphism $\pi$ from $H$ onto $A_5$, $\PSL(2,7)$, $\PSL(2,7)$ respectively. Since $N_p\trianglelefteq H$, $\pi(N_p)$ is normal in $\pi(H)$, and $\pi(H)/\pi(N_p)$ is a quotient of $H/N_p\cong K$, which is solvable. As $\pi(H)$ is simple and nonabelian, $\pi(N_p)=\pi(H)$. For $p=89,101,173$ the same argument applies to the Borel preimage in $Q_{\mathfrak p}$ (\S\ref{sec:picard}), which has epimorphisms onto $A_5$ and is a quotient of $H$ by Theorem~D. For $p=37$ this also shows $N_{37}\neq1$, although $H^{ab}\cong K^{ab}\cong\Z/2\oplus\Z/9$. In every other case \textsf{GAP} gives a subgroup $K$ with $\varphi^{-1}(K)^{ab}\not\cong K^{ab}$:
\begin{itemize}
\item $p=41$: $K=A_5$, index $574$, abelianization $\Z/8$;
\item $p=53$: $K=D_{54}$, $\Z/2\oplus\Z/9$;
\item $p=61$: $K=D_{122}$, $(\Z/2)^5\oplus(\Z/29)^2$;
\item $p=73$: $K=C_{73}\rtimes C_{12}$, $\Z/3\oplus\Z/4\oplus(\Z/5)^2$;
\item $p=89$: $K=D_{178}$, which has $23$-torsion;
\item $p=101$: $K=D_{202}$, $\Z/2\oplus(\Z/4)^4\oplus\Z/17\oplus(\Z/1499)^2$.
\end{itemize}
\end{proof}
The primes $29$, $1499$, $23$, $151$, $15877$, and so on, which occur here and do not divide $|S|$, are reminiscent of the large torsion primes in the homology of arithmetic groups.

\section{Results}

Table~\ref{tab:main} lists every prime $p\equiv1\pmod4$, $p\le\PMAX$, with $N_p^{ab}$ infinite, together with the constituents of $N_p^{ab}\otimes\Q$.
Notation:
\begin{itemize}
\item $\St$ is the Steinberg character (degree $p$).
\item $\pi_\theta^{(e)}$ is a principal series character (degree $p+1$) with $\theta$ of order $e$ on $\F_p^\times/\{\pm1\}$.
\item $\eta^{\pm}$ are the two characters of degree $(p+1)/2$.
\item $\sigma_\nu^{(e)}$ is a cuspidal character (degree $p-1$) with $\nu$ of order $e$ on the norm-one torus modulo $\pm1$.
\end{itemize}
An entry $c\cdot X^{(e)}$ means that each of the $\phi(e)/2$ (Euler $\phi$) Galois-conjugate characters of this type occurs with multiplicity $c$.

\begin{figure}[ht]
\centering\includegraphics[width=0.9\textwidth]{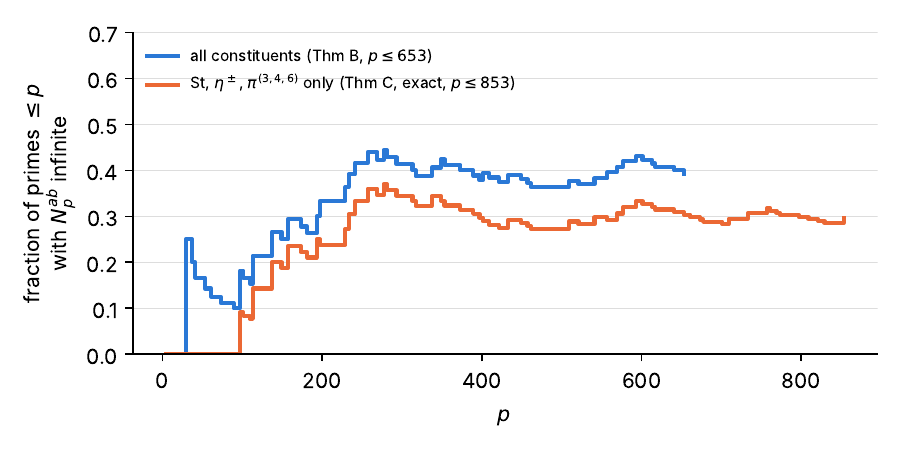}
\caption{Cumulative fraction of primes $q\equiv1\pmod4$, $q\le p$, with $N_q^{ab}$ infinite. Blue: all constituents (Theorem~B). Orange: only constituents detected by the exact Borel-type scan (Theorem~C).}\label{fig:frac}
\end{figure}

\begin{longtable}{rrl}
\caption{Primes $p\equiv1\pmod4$, $p\le\PMAX$, with $N_p^{ab}$ infinite.}\label{tab:main}\\
\toprule
$p$ & $\rk N_p^{ab}$ & constituents of $N_p^{ab}\otimes\Q$\\\midrule
\endfirsthead
\toprule
$p$ & $\rk N_p^{ab}$ & constituents\\\midrule
\endhead
29 & 28 & $\sigma^{(3)}$\\
97 & 98 & $\pi^{(6)}$\\
113 & 114 & $\pi^{(4)}$\\
137 & 545 & $\St + 3\sigma^{(3)}$\\
157 & 158 & $\pi^{(3)}$\\
193 & 582 & $(\eta^+{+}\eta^-) + \pi^{(12)}$\\
197 & 588 & $3\sigma^{(3)}$\\
229 & 460 & $2\pi^{(6)}$\\
233 & 467 & $\St + \pi^{(4)}$\\
241 & 242 & $\pi^{(6)}$\\
257 & 257 & $\St$\\
277 & 555 & $\St + \pi^{(3)}$\\
337 & 338 & $(\eta^+{+}\eta^-)$\\
349 & 696 & $\sigma^{(5)}$\\
401 & 804 & $\pi^{(10)}$\\
433 & 866 & $2\St$\\
509 & 509 & $\St$\\
541 & 3252 & $6\pi^{(6)}$\\
557 & 2780 & $5\sigma^{(3)}$\\
569 & 569 & $\St$\\
577 & 578 & $\pi^{(3)}$\\
593 & 594 & $\pi^{(4)}$\\
\bottomrule
\end{longtable}

\begin{longtable}{rlrrr}
\caption{Exact witnesses: $K\le\PSL(2,p)$, predicted rank from Table~\ref{tab:main} via Lemma~\ref{lem:transfer}, and the exact rank of $\varphi^{-1}(K)^{ab}$ computed in \textsf{GAP}.}\label{tab:wit}\\
\toprule
$p$ & $K$ & $[S:K]$ & predicted & exact\\\midrule
\endfirsthead
\toprule
$p$ & $K$ & $[S:K]$ & predicted & exact\\\midrule
\endhead
29 & $D_{30}$ & 406 & 1 & 1\\
97 & $C_{97}\rtimes C_{8}$ & 588 & 2 & 2\\
113 & $C_{113}\rtimes C_{14}$ & 456 & 2 & 2\\
137 & $C_{137}\rtimes C_{68}$ & 138 & 1 & 1\\
157 & $C_{157}\rtimes C_{26}$ & 474 & 2 & 2\\
193 & $C_{193}\rtimes C_{48}$ & 388 & 2 & 2\\
229 & $C_{229}\rtimes C_{19}$ & 1380 & 4 & 4\\
233 & $C_{233}\rtimes C_{116}$ & 234 & 1 & 1\\
241 & $C_{241}\rtimes C_{20}$ & 1452 & 2 & 2\\
257 & $C_{257}\rtimes C_{128}$ & 258 & 1 & 1\\
277 & $C_{277}\rtimes C_{138}$ & 278 & 1 & 1\\
337 & $C_{337}\rtimes C_{84}$ & 676 & 2 & 2\\
401 & $C_{401}\rtimes C_{20}$ & 4020 & 4 & 4\\
433 & $C_{433}\rtimes C_{216}$ & 434 & 2 & 2\\
\bottomrule
\end{longtable}

\begin{longtable}{rccccc}
\caption{Exact multiplicities in $N_p^{ab}\otimes\Q$ of $\St$, of $\eta^+$ (equal to that of $\eta^-$), and of $\pi^{(e)}$ for $e=3,4,6$, for the primes $p\equiv1\pmod 4$, $p\le\BMAX$, where at least one is nonzero. A dash means that $e\nmid\frac{p-1}{2}$, so that no such character exists.}\label{tab:exact}\\
\toprule
$p$ & $\St$ & $\eta^{\pm}$ & $\pi^{(3)}$ & $\pi^{(4)}$ & $\pi^{(6)}$\\\midrule
\endfirsthead
\toprule
$p$ & $\St$ & $\eta^{\pm}$ & $\pi^{(3)}$ & $\pi^{(4)}$ & $\pi^{(6)}$\\\midrule
\endhead
97 & 0 & 0 & 0 & 0 & 1\\
113 & 0 & 0 & -- & 1 & --\\
137 & 1 & 0 & -- & 0 & --\\
157 & 0 & 0 & 1 & -- & 0\\
193 & 0 & 1 & 0 & 0 & 0\\
229 & 0 & 0 & 0 & -- & 2\\
233 & 1 & 0 & -- & 1 & --\\
241 & 0 & 0 & 0 & 0 & 1\\
257 & 1 & 0 & -- & 0 & --\\
277 & 1 & 0 & 1 & -- & 0\\
337 & 0 & 1 & 0 & 0 & 0\\
433 & 2 & 0 & 0 & 0 & 0\\
509 & 1 & 0 & -- & -- & --\\
541 & 0 & 0 & 0 & -- & 6\\
569 & 1 & 0 & -- & 0 & --\\
577 & 0 & 0 & 1 & 0 & 0\\
593 & 0 & 0 & -- & 1 & --\\
709 & 2 & 0 & 0 & -- & 0\\
733 & 1 & 0 & 0 & -- & 0\\
757 & 2 & 0 & 0 & -- & 0\\
853 & 2 & 0 & 0 & -- & 0\\
\bottomrule
\end{longtable}

\section{The Picard group and congruence kernels of prime level}\label{sec:picard}

Let $O=\Z[i]$ and $\Gamma=\PSL_2(O)$, the Picard group. Let $p\equiv1\pmod4$ and $\mathfrak p=(p,i-r)$, a prime of degree one. Reduction modulo $\mathfrak p$ (with $i\mapsto r$) gives an epimorphism $\Gamma\to\PSL(2,p)$, whose kernel is the principal congruence subgroup $\Gamma(\mathfrak p)$. Let $E(\mathfrak p)\trianglelefteq\Gamma$ be the normal closure of the elementary matrices $u(x)=\begin{pmatrix}1&x\\0&1\end{pmatrix}$, $x\in\mathfrak p$. Write $S=\begin{pmatrix}0&-1\\1&0\end{pmatrix}$, $T=u(1)$, $U=u(i)$ and $L=\mathrm{diag}(-i,i)$; these generate $\Gamma$.

\begin{proof}[Proof of Theorem~D]
Since $\mathfrak p=\Z p+\Z(i-r)$, the group $E(\mathfrak p)$ is the normal closure of $T^p$ and $UT^{-r}$. Hence in $Q_{\mathfrak p}:=\Gamma/E(\mathfrak p)$ we have $T^p=1$ and $U=T^r$. Direct multiplication of $2\times2$ matrices over $\Z[i]$ gives the following identities in $\SL_2(O)$:
\[
US U^{-2}S=\begin{pmatrix}1&-i\\-2i&-1\end{pmatrix}\ (\text{trace }0),\qquad L=\pm\,(USU^{-1}SUS)^{-1},\qquad S^2=(ST)^3=-1 .
\]
The first shows that the image of $(b^rab^{-2r}a)^2$, namely the image of $(USU^{-2}S)^2$, is trivial in $Q_{\mathfrak p}$. Together with $S^2=T^p=(ST)^3=1$ in $Q_{\mathfrak p}$, this shows that $\psi$ is well defined. The second identity shows $L\in\langle S,U\rangle$, so $Q_{\mathfrak p}$ is generated by the images of $S$ and $T$, and $\psi$ is onto. It is compatible with the reductions to $\PSL(2,p)$ by construction, so $\psi(N_p)=\Gamma(\mathfrak p)/E(\mathfrak p)$.

For $p\ge5$ the group $\Gamma(\mathfrak p)$ is torsion-free, because the torsion of $\Gamma$ consists of elements of trace $0$ or $\pm1$. Since $O$ has class number one, every parabolic element of $\Gamma(\mathfrak p)$ is $\Gamma$-conjugate to some $u(x)$ with $x\in\mathfrak p$. So $E(\mathfrak p)$ is the subgroup generated by all parabolic elements of $\Gamma(\mathfrak p)$, and $\Gamma(\mathfrak p)/E(\mathfrak p)$ is the fundamental group of the space obtained from $M_{\mathfrak p}=\Gamma(\mathfrak p)\backslash\mathbb H^3$ by coning off the cusps. Rationally, $H_1$ of this space is $H_1(M_{\mathfrak p};\Q)$ modulo the image of $H_1(\partial M_{\mathfrak p};\Q)$, which is dual to the interior cohomology $H^1_!(M_{\mathfrak p};\Q)=\ker\big(H^1(M_{\mathfrak p})\to H^1(\partial M_{\mathfrak p})\big)$. By Harder's theory~\cite{Harder}, this is the cuspidal cohomology, i.e.\ weight-two cusp forms for $\Gamma(\mathfrak p)$. The inequality follows because $N_p^{ab}$ maps onto $(\Gamma(\mathfrak p)/E(\mathfrak p))^{ab}$.
\end{proof}

\begin{remark}[Mason's work]
Mason~\cite{Mason} studied the quotients $\SL_2(O_d,\mathfrak q)/E(\mathfrak q)$, where $E(\mathfrak q)$ is the normal subgroup of $\SL_2(O_d)$ generated by the $\mathfrak q$-elementary matrices, and showed that for most $d$ they have free non-cyclic quotients. His arguments rest on free quotients of the Bianchi groups obtained from Zimmert's construction~\cite{Zimmert}, which gives nothing for $O=\Z[i]$: the Zimmert set of discriminant $-4$ is empty. By Theorem~D, an affirmative answer to Problem~8.44 would follow from a Gaussian analogue of Mason's results at degree-one prime levels, namely $[\Gamma(\mathfrak p):E(\mathfrak p)]=\infty$ for all but finitely many such $\mathfrak p$. In this sense Problem~8.44 is a congruence-kernel problem for the Picard group, which fits Mennicke's role in the congruence subgroup problem~\cite{Serre} and the topological motivation recorded in the Notebook~\cite{GM}.
\end{remark}

\begin{conjecture}\label{conj:iso}
$\psi$ is an isomorphism for every $p\equiv1\pmod4$.
\end{conjecture}

Using Fine's presentation $\Gamma=\langle a,l,t,u\mid a^2,l^2,(al)^2,(tl)^2,(ul)^2,(at)^3,(ual)^3,[t,u]\rangle$~\cite{Fine}, we have $Q_{\mathfrak p}=\Gamma/\langle\langle t^p,ut^{-r}\rangle\rangle$, which can be compared with $G_p$ in \textsf{GAP}. The evidence for the conjecture is as follows.
\begin{enumerate}
\item For $p\in\{29,37,41,53\}$ (respectively $p\in\{29,61,73\}$), the preimages in $G_p$ and in $Q_{\mathfrak p}$ of every conjugacy class of subgroups $1<K<\PSL(2,p)$ of index at most $1500$ (respectively $3000$) have identical abelian invariants, torsion included.
\item The same holds for $K$ a Borel subgroup for all $p\le 97$ and for $p=173,277,317$.
\item \emph{Equality of rational homology.} We ran the Fox-calculus engine of \S\ref{sec:method} directly on Fine's presentation of $Q_{\mathfrak p}$ (ten relators, four generators, with $l\mapsto\mathrm{diag}(-r,r)$, $u\mapsto u(r)$). Since $Q_{\mathfrak p}$ is a quotient of $G_p$, every constituent of $N_p^{ab}\otimes\Q$ that vanishes for $G_p$ vanishes for $Q_{\mathfrak p}$. For every one of the \NINF{} primes of Table~\ref{tab:main} and every nonzero constituent listed there, we find the same multiplicity for $Q_{\mathfrak p}$ as for $G_p$, again modulo two auxiliary primes. Thus, modulo the caveat of Theorem~B, $N_p^{ab}\otimes\Q\cong(\Gamma(\mathfrak p)/E(\mathfrak p))^{ab}\otimes\Q\cong H^1_!(\Gamma(\mathfrak p);\Q)^{*}$ for all $p\le\PMAX$, independently of Conjecture~\ref{conj:iso}.
\item Conjecture~\ref{conj:iso} is equivalent to the relations $\lambda^2=(a\lambda)^2=(b\lambda)^2=1$ in $G_p$, where $\lambda=ab^{-r}ab^{r}ab^{-r}$ (the relator $(ual)^3$ forces $l=\lambda$). For $p=29$, an attempt to verify these with \textsf{KBMAG}~\cite{KBMAG} exceeded its word-difference limits.
\end{enumerate}
Under Conjecture~\ref{conj:iso}, Tables~\ref{tab:main} and~\ref{tab:exact} give the $\PSL(2,p)$-module $H^1_!(\Gamma(\mathfrak p);\Q)$, i.e.\ the weight-two cuspidal cohomology of the principal congruence subgroups of prime level of the Picard group. In particular, the Steinberg multiplicity is $\dim H^1_!(\Gamma_0(\mathfrak p);\Q)$.

The non-congruence computations of \S\ref{sec:noncong} can be repeated verbatim for $Q_{\mathfrak p}$, and they give a statement about the Picard group that does not depend on Conjecture~\ref{conj:iso}.

\begin{corollary}\label{cor:bianchi}
Let $\mathfrak p\subset\Z[i]$ be a prime of degree one.
\begin{enumerate}
\item If $N\mathfrak p\in\{\NCQLIST\}$, then $\Gamma(\mathfrak p)/E(\mathfrak p)$ is infinite, although its abelianization is finite. In particular, $E(\mathfrak p)$ has infinite index in $\Gamma(\mathfrak p)$.
\item If $N\mathfrak p=37$, then $\Gamma(\mathfrak p)/E(\mathfrak p)$ maps onto $A_5$. In particular, $E(\mathfrak p)\neq\Gamma(\mathfrak p)$, although $\Gamma(\mathfrak p)$ has no cuspidal cohomology.
\end{enumerate}
\end{corollary}
\begin{proof}
The abelianization of $\Gamma(\mathfrak p)/E(\mathfrak p)$ is a quotient of $N_p^{ab}$, which is finite for these primes (Theorem~B). The ideal $\bar{\mathfrak p}=(p,i+r)$ gives the same groups up to complex conjugation, so we may take $\mathfrak p=(p,i-r)$. For (1), let $K$ and $q$ be as in Table~\ref{tab:noncong} and let $H_Q$ be the preimage of $K$ in $Q_{\mathfrak p}$. In each case \textsf{GAP} gives a Tietze presentation of $H_Q$, and the twisted computation finds characters $\chi\colon H_Q\to\Z/q$ with $H^1\ne0$. The exact abelianized Reidemeister--Schreier computation then gives
\[
b_1(\ker\chi)=11-10=1,\quad 31-27=4,\quad 23-21=2,\quad 73-72=1
\]
for $p=61,73,109,181$ respectively (Schreier generators minus rank over $\Q$), matching the values for $G_p$. For $p=181$ we used $K=C_{181}\rtimes C_{15}$ (index $1092$); in $G_{181}$ this $K$ also gives a witness with $b_1=1$, alongside the one in Table~\ref{tab:noncong}. For $p=41,53$, the kernels of the epimorphisms from the Borel preimage $H_Q$ onto $\PSL(2,7)$ have $b_1=15$ and $6$, matching Theorem~\ref{thm:41}; for $p=89,101$, Theorem~\ref{thm:41} is itself a statement about $Q_{\mathfrak p}$. Since $\ker\chi$ has finite index in $Q_{\mathfrak p}$, $Q_{\mathfrak p}$ is infinite, hence so is its finite-index subgroup $\Gamma(\mathfrak p)/E(\mathfrak p)$. For (2), the Borel preimage in $Q_{\mathfrak p}$ has a $3$-generator presentation in each case, with the same abelianization as in $G_p$. \textsf{GAP} finds epimorphisms onto $A_5$ for $p=37$ and onto $\PSL(2,7)$ for $p=41,53$; the numbers of such epimorphisms up to automorphisms ($1$, $1$, $2$) are the same as for $G_p$. The argument of Proposition~\ref{prop:nontriv} then applies verbatim.
\end{proof}

Mason's methods~\cite{Mason} do not apply to $d=1$, and we are not aware of corresponding results for the subgroups $E(\mathfrak p)$ of $\PSL_2(\Z[i])$ of prime level. Corollary~\ref{cor:bianchi} shows that already for small prime level the congruence kernel $\Gamma(\mathfrak p)/E(\mathfrak p)$ can be infinite with finite abelianization. Its infiniteness is therefore invisible to cuspidal cohomology.

\subsection{Comparison with Elstrodt--Grunewald--Mennicke (1982)}
In~\cite{EGM}, Elstrodt, Grunewald and Mennicke tabulate, for every degree-one prime $\mathfrak p$ of $\Z[i]$ with $N\mathfrak p<400$, the rank of $\Gamma_0(\mathfrak p)^{ab}$ and its $q$-ranks for primes $q$. They observe that the rank is first positive at $N\mathfrak p=137$.
In our computations, the preimage $\varphi^{-1}(B)$ of a Borel subgroup has the same rank and the same odd torsion as $\Gamma_0(\mathfrak p)^{ab}$ in every case we checked directly; only $2$-parts differ, as expected after dividing by $E(\mathfrak p)$. We can therefore compare Theorem~C with their table:
\begin{itemize}
\item \emph{Ranks.} Their table has $\rk\Gamma_0(\mathfrak p)^{ab}=1$ exactly for $N\mathfrak p\in\{137,233,257,277\}$ and $0$ for the other $33$ primes below $400$. This agrees exactly with our Steinberg multiplicities.
\item \emph{Odd torsion.} The $q$-ranks of the torsion for odd $q$ agree for $33$ of the $36$ primes, including large torsion primes such as $37,43,67,73,79,97$.
\item \emph{The three exceptions} are $N\mathfrak p=173,277,317$. There we recomputed $\Gamma_0(\mathfrak p)^{ab}$ directly in $\Gamma$ and obtained $\Z/2^3\oplus\Z/5\oplus\Z/43$, $\Z\oplus\Z/2^4\oplus(\Z/3)^3\oplus\Z/5\oplus\Z/23$ and $\Z/2^3\oplus\Z/3\oplus\Z/11\oplus\Z/79$, in agreement with our values for $G_p$. We believe the corresponding entries of the table, as available to us in scanned form, contain misprints.
\end{itemize}

\section{Beyond abelian invariants: non-congruence covers}\label{sec:noncong}

When $N_p^{ab}$ is finite, every congruence subgroup $\varphi^{-1}(K)$ of $G_p$ has finite abelianization. Infiniteness of $G_p$ can then only be detected by subgroups of finite index that do not contain $N_p$, i.e.\ \emph{non-congruence} subgroups. These exist as soon as some $\varphi^{-1}(K)^{ab}$ is larger than $K^{ab}$ (Proposition~\ref{prop:nontriv}). Our procedure is as follows.
\begin{enumerate}
\item Compute a Tietze-reduced presentation of $H=\varphi^{-1}(K)$ (Reidemeister--Schreier in \textsf{GAP}).
\item For a prime $q$ dividing the torsion of $H^{ab}$, compute $\operatorname{Hom}(H,\Z/q)\cong(\Z/q)^k$.
\item For every character $\chi$ of $H$ through $(\Z/q)^k$, compute the twisted cohomology $\dim H^1(H;\F_\ell(\chi))$, with $\ell\equiv1\pmod q$, by one-dimensional Fox calculus. The prefix sums of each relator are tabulated in $(\Z/q)^k$, so a single discrete Fourier transform evaluates all characters at once. By Shapiro's lemma~\cite{Brown}, $b_1(\ker\chi)=\sum_{j=1}^{q-1}\dim H^1(H;\mathbb{C}(\chi^j))$, since the trivial character contributes $b_1(H)=0$. The $q-1$ summands are Galois conjugate, so they are equal. The values modulo $\ell$ are upper bounds for the values over $\mathbb{C}$.
\item For each $\chi$ with positive value, compute $b_1(\ker\chi)$ exactly: abelianized Reidemeister--Schreier over the $q$ cosets of $\ker\chi$, followed by an exact rank computation over $\Z$.
\end{enumerate}

\begin{theorem}\label{thm:61}
$G_p$ is infinite for $p\in\{\NCLIST\}$, although $N_p^{ab}$ is finite for these primes. More precisely, for each such $p$, Table~\ref{tab:noncong} gives a subgroup $K$ of a Borel subgroup of $\PSL(2,p)$ and an epimorphism $\chi\colon H=\varphi^{-1}(K)\to\Z/q$ whose kernel has infinite abelianization.
\end{theorem}
\begin{proof}
For each row of Table~\ref{tab:noncong} the exact abelianized Reidemeister--Schreier computation for $\ker\chi$ gives the stated number of Schreier generators (after removing a spanning tree) and a relation matrix of the stated rank over $\Q$. The difference is $b_1(\ker\chi)>0$. In each case this agrees with the twisted computation of step~3. For $p=61$ we also found a second, independent witness: for $K=D_{122}$ (index $930$), $H^{ab}\cong(\Z/2)^5\oplus(\Z/29)^2$. Of the five maps $H\to\Z/2$ in the basis returned by \textsf{GAP}, exactly one has a kernel with $b_1=1$, while all $840$ nontrivial characters through $(\Z/29)^2$ have $H^1=0$.
\end{proof}

\begin{remark}\label{rem:Qsuffices}
By Theorem~D, $\psi\colon G_p\to Q_{\mathfrak p}$ is onto and compatible with the maps to $\PSL(2,p)$, so it maps $\varphi^{-1}(K)$ onto the preimage of $K$ in $Q_{\mathfrak p}$. Hence every finite-index subgroup of $Q_{\mathfrak p}$ with infinite abelianization pulls back to one of $G_p$, and every quotient of a preimage in $Q_{\mathfrak p}$ is a quotient of the corresponding preimage in $G_p$. Since Fine's presentation gives much smaller Tietze presentations (for example $3$ generators for the Borel preimage when $p=37,41,53$, against $3,4,5$ for $G_p$), searches can be run in $Q_{\mathfrak p}$ and their positive results transferred to $G_p$ without assuming Conjecture~\ref{conj:iso}.
\end{remark}

Cyclic covers are not the only source of witnesses. For $p\in\{37,41,53,89,101,173\}$ the Borel preimage maps onto a nonabelian simple group (Proposition~\ref{prop:nontriv}), and the kernels of these maps can be examined in the same way.

\begin{theorem}\label{thm:41}
$G_{41}$, $G_{53}$, $G_{89}$ and $G_{101}$ are infinite. More precisely, let $p\in\{41,53\}$, let $H=\varphi^{-1}(B)$ for a Borel subgroup $B$ of $\PSL(2,p)$, so $[G_p:H]=p+1$, and let $\pi\colon H\to\PSL(2,7)$ be an epimorphism as in Proposition~\ref{prop:nontriv}. Then $L=\ker\pi$ has index $168(p+1)$ in $G_p$, and
\[
L^{ab}\cong\Z^{15}\oplus\Z/2\oplus(\Z/4)^8\oplus\Z/5\quad(p=41),\qquad b_1(L)=6\quad(p=53).
\]
For $p=89$, the Borel preimage in $Q_{\mathfrak p}$ has two epimorphisms onto $A_6$ up to automorphisms; their kernels, of index $360\cdot90=32400$ in $Q_{\mathfrak p}$, have $b_1=24$ and $b_1=38$. For $p=101$, the Borel preimage in $Q_{\mathfrak p}$ has four epimorphisms onto $A_5$ up to automorphisms, and one of their kernels, of index $60\cdot102$, has $b_1=13$; it also maps onto $\PSL(2,7)$, with kernel of $b_1=19$. In both cases the preimages in $G_p$ therefore have infinite abelianization.
\end{theorem}
\begin{proof}
For $p=41$, \textsf{GAP} gives a $4$-generator presentation of $H$ with $H^{ab}\cong\Z/2\oplus\Z/4\oplus\Z/5$, and a Tietze-reduced presentation of $L$ with $297$ generators whose abelian invariants are as stated. Independently, the abelianized Reidemeister--Schreier computation over the regular action of $H$ on the $168$ cosets of $L$ gives $505$ Schreier generators and a relation matrix of rank exactly $490$ over $\Q$, so $b_1(L)=15$. For $p=53$, $H$ has a $5$-generator presentation with $H^{ab}\cong\Z/2\oplus\Z/13$, and the same computation gives $673$ Schreier generators and rank $667$, so $b_1(L)=6$. For $p=89$, the Borel preimage in $Q_{\mathfrak p}$ has a $4$-generator presentation with abelianization $\Z/4\oplus(\Z/11)^2$. The regular actions of the two maps onto $A_6$ give $1081$ Schreier generators and relation matrices of exact rank $1057$ and $1043$ over $\Q$. For $p=101$, the Borel preimage in $Q_{\mathfrak p}$ has a $5$-generator presentation with abelianization $\Z/2\oplus\Z/17\oplus\Z/25$; the two kernels give $241$ and $673$ Schreier generators and exact ranks $228$ and $654$ (the other three kernels of maps onto $A_5$ have $b_1=0$). The statements for $G_{89}$ and $G_{101}$ follow by Remark~\ref{rem:Qsuffices}.
\end{proof}

Since $N_p^{ab}$ is finite for $p=41,53$, these $L$ are non-congruence subgroups. The corresponding computations in $Q_{\mathfrak p}$ (Remark~\ref{rem:Qsuffices}) give the same values: $b_1=337-322=15$ for $p=41$ and $b_1=337-331=6$ for $p=53$, the latter for both epimorphisms onto $\PSL(2,7)$. For $p=53$, the Borel preimage in $Q_{\mathfrak p}$ also maps onto $\PSL(2,8)$ (twice) and onto $\PSL(2,13)$ (six times, up to automorphisms); the kernels of the two maps onto $\PSL(2,8)$ have $b_1=1009-995=14$.

The presentations of the groups $H$ and the maps $\chi$ are included with the data files, so each row can be rechecked independently with any program that computes ranks of integer matrices. Theorem~\ref{thm:61} shows that the plateau in Figure~\ref{fig:frac} is, at least in part, an artefact of the abelian invariants of $N_p$ and not evidence against Mennicke's expectation. Among the primes $p\le\NCMAX$ with $N_p^{ab}$ finite, the cases not covered by Theorems~\ref{thm:61} and~\ref{thm:41} are \NCREST. Here every cover we tried has $b_1=0$ (Table~\ref{tab:noncong0}). For $p=173$, the Borel preimage in $Q_{\mathfrak p}$ has two epimorphisms onto $A_5$, but both kernels have $b_1=0$. For $p=149$, the searches for epimorphisms onto small simple groups did not finish: the Tietze presentations of the Borel preimages have $7$ generators.

\begin{table}[ht]\centering
\caption{Non-congruence witnesses: primes with $N_p^{ab}$ finite but $G_p$ infinite. $H=\varphi^{-1}(K)$; $\chi\colon H\to\Z/q$; ``gens'' is the number of free generators of $\ker\chi$ after removing a spanning tree, ``rank'' the exact rank over $\Q$ of its abelianized relation matrix, and $b_1=\text{gens}-\text{rank}$.}\label{tab:noncong}
\begin{tabular}{rlrlrrrr}\toprule
$p$ & $K$ & $[G_p:H]$ & cover & $[G_p:\ker\chi]$ & gens & rank & $b_1$\\\midrule
61 & $C_{61}\rtimes C_{10}$ & 186 & $\Z/2$ & 372 & 29 & 28 & 1\\
73 & $C_{73}\rtimes C_{12}$ & 222 & $\Z/5$ & 1110 & 96 & 92 & 4\\
109 & $C_{109}\rtimes C_{18}$ & 330 & $\Z/2$ & 660 & 73 & 71 & 2\\
181 & $C_{181}\rtimes C_{30}$ & 546 & $\Z/2$ & 1092 & 129 & 128 & 1\\
\bottomrule\end{tabular}
\end{table}

\begin{table}[ht]\centering
\caption{Cyclic covers without a witness: for each $K$, all characters of $H=\varphi^{-1}(K)$ of order $q$ (for each listed prime $q$ dividing the extra torsion of $H^{ab}$, through the full elementary abelian $q$-quotient) have vanishing twisted $H^1$. For $p=41,53,89,101$, witnesses of another kind are given in Theorem~\ref{thm:41}.}\label{tab:noncong0}
\begin{tabular}{rlrl}\toprule
$p$ & $K$ & $[G_p:H]$ & $q$\\\midrule
37 & $C_{37}\rtimes C_{18}$ & 38 & 2, 3, 5$^{*}$\\
41 & $C_{41}\rtimes C_{10}$ & 84 & 2, 5\\
41 & $C_{41}\rtimes C_{5}$ & 168 & 2, 5\\
41 & $A_5$ & 574 & 2\\
53 & $D_{54}$ & 1378 & 2, 3\\
89 & $C_{89}\rtimes C_{22}$ & 180 & 2, 5, 11\\
89 & $C_{89}\rtimes C_{11}$ & 360 & 3, 5, 11\\
89 & $D_{178}$ & 1980 & 2, 5, 11\\
101 & $C_{101}\rtimes C_{50}$ & 102 & 2, 5, 17\\
101 & $C_{101}\rtimes C_{25}$ & 204 & 5, 17\\
149 & $C_{149}\rtimes C_{74}$ & 150 & 2, 7, 37\\
149 & $C_{149}\rtimes C_{37}$ & 300 & 7, 37\\
173 & $C_{173}\rtimes C_{86}$ & 174 & 2, 5, 43\\
173 & $C_{173}\rtimes C_{43}$ & 348 & 5, 43\\
\bottomrule\end{tabular}

\par\smallskip\footnotesize $^{*}$For $p=37$: all subgroups of index $\le12$ of $H$, and the characters of order $2,3,5$ of those of index $5$ and $12$; see Question~\ref{q:37}.
\end{table}

\section{Open questions}\label{sec:open}

\begin{question}\label{q:37}
Is $G_{37}$ infinite? By Proposition~\ref{prop:nontriv}, $G_{37}\not\cong\PSL(2,37)$ and $N_{37}$ maps onto $A_5$, so $|G_{37}|\ge60\,|\PSL(2,37)|$. However, every finite-index subgroup we examined has finite abelianization:
\begin{itemize}
\item every preimage $\varphi^{-1}(K)$ with $[S:K]\le 2000$ has the same abelianization as $K$, and $N_{37}^{ab}$ has no $\ell$-torsion for any auxiliary prime $\ell\nmid|S|$;
\item the subgroups of index at most $12$ in the Borel preimage $H$ (of indices $2,\allowbreak 3,\allowbreak 5,\allowbreak 6,\allowbreak 6,\allowbreak 9,\allowbreak 10,\allowbreak 10,\allowbreak 12,\allowbreak 12,\allowbreak 12$ in $H$) all have finite abelianization. This includes the kernels of $H\to A_5$ and $H\to C_2\times A_5$, and the kernels of all maps to $\Z/2,\Z/3,\Z/5$ from the subgroups of index $5$ and $12$;
\item the kernel $L$ of $H\to A_5$ (index $2280$ in $G_{37}$) has $L^{ab}\cong(\Z/2)^2\oplus\Z/9$, and all characters of $L$ of order $2$ and $3$ have vanishing twisted $H^1$;
\item among nonabelian simple groups, the Borel preimage in $Q_{\mathfrak p}$ maps onto $A_5$ but onto none of $\PSL(2,q)$ for $q\in\{7,8,11,13,16,17,19,23,25,27,29,31,32,37,41,43,47,49,53\}$, $A_6$, $A_7$, $A_8$, $\PSL(3,3)$, $\PSL(3,4)$, $\mathrm{PSU}(3,3)$, $\mathrm{PSp}(4,3)$ or $M_{11}$.
\end{itemize}
Coset enumeration over $\langle b\rangle$ (\textsf{ACE}~\cite{ACE}; HLT, Felsch and Sims strategies, $8\cdot10^7$ cosets) does not complete, although $[\PSL(2,37):\langle b\rangle]=666$.
\end{question}

\begin{question}
Is there a uniform reason why only characters attached to $\theta$ or $\nu$ of small order occur? A positive answer would suggest a route to the problem itself: an infinite family of $p$ for which $\St$, or a fixed small-order constituent, provably occurs in $N_p^{ab}\otimes\Q$ would settle Problem~8.44 in the affirmative for that family.
\end{question}

\section{Computations and disclosure}

All computations were done with \textsf{GAP}~4.14.0~\cite{GAP} (with the packages \textsf{ACE}~\cite{ACE} and \textsf{KBMAG}~\cite{KBMAG}) and with Python/NumPy scripts. These implement the models of \S\ref{sec:method}, exact modular linear algebra for $\ell<2^{31}$, and the Fox matrices. The scripts, presentations, maps and logs needed to recheck every exact statement are provided as supplementary data.

\subsection*{Data availability}
The supplementary archive contains, for every exact statement in the paper, the presentations, homomorphisms and permutation actions used, together with self-contained Python scripts that recompute the stated ranks using only exact integer and rational arithmetic, and the \textsf{GAP} scripts that produced the data. A README file maps each theorem to the files that verify it.

\subsection*{Declaration of generative AI use}
The author used the AI system Claude Opus~5 (Anthropic) as a supplementary tool. It was used to write and run the Python and \textsf{GAP} code that derived and calculated the computational values reported in this paper, and to help prepare an initial draft of the manuscript. The author directed the work, revised the manuscript, reviewed every argument and computational result, and takes full responsibility for the content. Every claim labelled ``exact'' rests on a computation that can be rerun from the supplementary data.

\subsection*{Disclosure statement}
The author reports there are no competing interests to declare.

\subsection*{Funding}
This research received no external funding.


\begin{thebibliography}{99}
\bibitem{K} E.~I.~Khukhro, V.~D.~Mazurov (eds.), \emph{Unsolved Problems in Group Theory. The Kourovka Notebook}, No.~21, arXiv:1401.0300v48 (2026).
\bibitem{GM} F.~Grunewald, J.~Mennicke, Some 3-manifolds arising from $\PSL_2(\Z[i])$, Arch.\ Math.\ \textbf{35} (1980), 275--291.
\bibitem{EGM} J.~Elstrodt, F.~Grunewald, J.~Mennicke, $\PSL(2)$ over imaginary quadratic integers, Ast\'erisque \textbf{94} (1982), 43--60, \S4.
\bibitem{Fox} R.~H.~Fox, Free differential calculus I, Ann.\ of Math.\ \textbf{57} (1953), 547--560.
\bibitem{PS} I.~Piatetski-Shapiro, \emph{Complex Representations of $\GL(2,K)$ for Finite Fields $K$}, Contemp.\ Math.\ \textbf{16}, AMS, 1983.
\bibitem{Bump} D.~Bump, \emph{Automorphic Forms and Representations}, Cambridge Univ.\ Press, 1997, \S4.1.
\bibitem{Brown} K.~S.~Brown, \emph{Cohomology of Groups}, Springer, 1982.
\bibitem{Mason} A.~W.~Mason, Free quotients of congruence subgroups of Bianchi groups, Math.\ Ann.\ \textbf{293} (1992), 65--76.
\bibitem{Zimmert} R.~Zimmert, Zur $\SL_2$ der ganzen Zahlen eines imagin\"ar-quadratischen Zahlk\"orpers, Invent.\ Math.\ \textbf{19} (1973), 73--82.
\bibitem{Fine} B.~Fine, \emph{Algebraic Theory of the Bianchi Groups}, Marcel Dekker, 1989.
\bibitem{Serre} J.-P.~Serre, Le probl\`eme des groupes de congruence pour $\SL_2$, Ann.\ of Math.\ \textbf{92} (1970), 489--527.
\bibitem{Harder} G.~Harder, Eisenstein cohomology of arithmetic groups. The case $\GL_2$, Invent.\ Math.\ \textbf{89} (1987), 37--118.
\bibitem{ACE} G.~Havas, C.~Ramsay, \textsf{ACE} -- Advanced Coset Enumerator, \textsf{GAP} package.
\bibitem{KBMAG} D.~F.~Holt, \textsf{KBMAG} -- Knuth--Bendix on Monoids and Automatic Groups, \textsf{GAP} package.
\bibitem{GAP} The GAP Group, \emph{GAP -- Groups, Algorithms, and Programming}, Version 4.14.0, 2024.
\end{thebibliography}
\end{document}